\documentclass[onecolumn,11pt]{article}

\usepackage[utf8]{inputenc}
\usepackage[a4paper,margin=25mm]{geometry}
\usepackage{authblk}

\usepackage{setspace}
\usepackage{xpatch}
\usepackage{nicefrac}

\usepackage{amsmath,amssymb,amsthm}
\usepackage{blkarray}
\usepackage{booktabs}

\usepackage{graphicx}
\usepackage{subcaption}

\usepackage[table,xcdraw]{xcolor}
\usepackage{pgf,tikz}
\usetikzlibrary{arrows,automata}

\usepackage{fancyhdr}
\providecommand{\keywords}[1]{\textbf{Keywords:} #1}

\usepackage{pgfplots,multicol}
\pgfplotsset{compat=1.18}

\usepackage{times}
\usepackage[labelfont=bf,figurename=Fig.,labelsep=period]{caption}
\usepackage{secdot}
\usepackage[compact]{titlesec}

\titleformat{\section}{\bfseries}{\thesection}{1pt}{.~}
\titleformat{\subsection}{\normalfont\normalsize}{\thesubsection}{1pt}{~}
\titleformat{\subsubsection}{\normalfont\normalsize}{\thesubsubsection}{1pt}{~}
\titlespacing{\subsection}{0pt}{0.4cm}{0pt}
\titlespacing{\subsubsection}{0pt}{0.4cm}{0pt}

\newtheorem{theorem}{Theorem}[section]
\newtheorem{proposition}[theorem]{Proposition}
\newtheorem{corollary}[theorem]{Corollary}
\newtheorem{lemma}[theorem]{Lemma}
\newtheorem{remark}[theorem]{Remark}
\newtheorem{example}[theorem]{Example}

\title{Optimal Bipartite Interconnections for Algebraic Connectivity}
\author[1]{Kalpesh M. Popat}
\author[2,*]{Havva Kırgız}

\affil[1]{Department of Mathematics, Saurashtra University, Rajkot, India, kalpeshmpopat@gmail.com}
\affil[2]{Necmettin Erbakan University, Konya, Turkiye\\

*Corresponding author: havva.kirgiz@erbakan.edu.tr}
\date{}

\begin{document}

\maketitle
\begin{abstract}
In this paper, we investigate the algebraic connectivity of networks obtained by joining two complete graphs through a prescribed number of bipartite interconnection edges. By passing to the complementary defect graph of the interconnection, we formulate the extremal problem in terms of the Laplacian structure of the missing links. We determine optimal configurations in the dense interconnection regime and characterize how the defect should be distributed in order to maximize the Fiedler eigenvalue. The analysis covers both the acyclic range, where optimal defect graphs are governed by components of minimum Laplacian spectral radius, and a cyclic regime in which optimality is attained by $2$-regular defect structures. We also describe the associated Fiedler eigenvectors and show that their dominant support is determined by the largest defect components. 
\end{abstract}

\keywords{Algebraic connectivity; Laplacian spectral radius; bipartite graph; graph complement; extremal graph theory}

\section{Introduction}
The algebraic connectivity of a graph, introduced by Fiedler
\cite{Fiedler1973}, is the second smallest eigenvalue of its Laplacian
matrix. For a graph $G$ of order $N$, whose Laplacian eigenvalues are
ordered as
\[
0=\lambda_1(G)\leq \lambda_2(G)\leq\cdots\leq\lambda_N(G),
\]
the quantity $\lambda_2(G)$ provides a fundamental spectral measure of
connectivity. Besides its classical role in spectral graph theory, it
appears naturally in several network processes. In particular, for
standard continuous-time consensus dynamics, a larger value of
$\lambda_2(G)$ corresponds to a faster asymptotic convergence rate;
see, for example, \cite{OlfatiSaber2007,MesbahiEgerstedt2010}.

This connection has motivated a substantial amount of work on the
problem of increasing or maximizing algebraic connectivity by modifying
the edge set of a graph. Ghosh and Boyd \cite{GhoshBoyd2006} considered
the problem of selecting a prescribed number of edges from a set of
candidate edges so as to maximize algebraic connectivity, and developed
optimization-based approximations for this generally difficult
combinatorial problem. Ogiwara, Fukami and Takahashi
\cite{Ogiwara2017} studied maximizers of algebraic connectivity among
graphs with fixed order and size. Related optimization problems have
also been investigated for interconnected and multilayer networks;
see, among others, \cite{Shakeri2016,Tavasoli2024}.

Another approach to constructing large networks from smaller ones is
provided by graph gluing. Contreras, Toriyama and Yu
\cite{Contreras2020} studied the Laplacian spectra of graphs obtained
by bridge and interface gluing. More recently, Moghadam and Kandel
\cite{MoghadamKandel2026} considered graph gluing in networked
multi-agent systems and emphasized its effect on consensus
performance. In particular, if two graphs $G_1$ and $G_2$ are joined
by $k$ bridge edges, they obtained the bound
\[
\lambda_2(G_1 \sqcup_B G_2) \le
\frac{k}{|V(G_1)|}
+
\frac{k}{|V(G_2)|}.
\]
Thus the number of interconnection edges gives a natural restriction on
the algebraic connectivity of the resulting network.

The preceding bound, however, does not determine how a fixed number of
unweighted interconnection edges should be placed. This distinction
is important: optimization of weighted interlayer couplings has been
studied in the multilayer-network literature, where regularity
conditions arise naturally in connection with the corresponding
budget bound \cite{Shakeri2016,Tavasoli2024}. Here we consider a
different, purely discrete extremal problem, in which the two component
graphs are fixed complete graphs, every interconnection edge has unit
weight, and exactly $k$ such edges must be selected.

More precisely, let $K_m$ and $K_n$ be vertex-disjoint complete graphs
with vertex sets $X$ and $Y$, respectively, and let
$B\subseteq K_{m,n}$ be a bipartite graph with bipartition $(X,Y)$.
We write
\[
G_B=K_m\sqcup_BK_n
\]
for the graph obtained by adding the edges of $B$ between the two
complete graphs. For fixed $m,n$ and $k$, we study the extremal
quantity
\[
\Phi_{m,n}(k)
=
\max_{\substack{
B\subseteq K_{m,n}\\
|E(B)|=k}}
\lambda_2(G_B).
\]
Thus the total number of available interconnection links is prescribed,
and the problem is to determine their optimal placement. Our approach is based on the edges that are \emph{not} used for the
interconnection. Put $r=mn-k$ and define the defect graph
\[
D_B=K_{m,n}-B.
\]
Since both $K_m$ and $K_n$ are complete, $D_B$ is precisely the
ordinary complement of $G_B$ inside the complete graph $K_{m+n}$. The
standard spectral relation between a graph and its complement then
gives the exact identity
\[
\lambda_2(G_B)
=
m+n-\mu(D_B),
\]
where $\mu(D_B)$ denotes the Laplacian spectral radius of $D_B$.
Consequently, maximizing the algebraic connectivity of $G_B$ is
equivalent to minimizing the Laplacian spectral radius of the graph
formed by the missing interconnection edges. This reduction, which
transforms a spectral optimization into a purely combinatorial one on
$D_B$, makes it possible to obtain exact extremal results without
introducing edge weights or additional irregularity parameters.

Two natural regimes turn out to be exactly solvable in the acyclic
range $1\leq r\leq m+n-1$. When at most $\min\{m,n\}$ interconnection
edges are missing, we prove that
\[
\Phi_{m,n}(mn-r)=m+n-2,
\]
attained precisely when the missing edges form a matching: the
optimal strategy is to distribute the missing links among distinct
vertices. Once a matching of the missing edges is no longer possible,
but they can still be decomposed into components of orders two and
three, we prove instead that
\[
\Phi_{m,n}(mn-r)=m+n-3,
\]
with extremal defect graphs characterized exactly as disjoint unions
of copies of $P_2$ and $P_3$, together with isolated vertices. In the
balanced case $m=n=q$, these two results yield the explicit first two
levels
\[
\Phi_{q,q}(q^2-r)
=
\begin{cases}
2q-2,
&
1\leq r\leq q,\\[1mm]
2q-3,
&
q<r\leq\left\lfloor\dfrac{4q}{3}\right\rfloor.
\end{cases}
\]
Both estimates are instances of a single phenomenon: throughout the
entire acyclic range, $\Phi_{m,n}(mn-r)$ is governed by the largest
number of vertex-disjoint paths into which the $r$ missing edges can
be spread, subject to the bipartition constraints. The general
statement is Theorem~\ref{thm1}, with the two estimates above
recovered as Corollaries~\ref{cor1}
and~\ref{cor2}. Hence, near the complete interconnection,
the optimal algebraic connectivity exhibits discrete spectral plateaus
determined by the structure of the missing links rather than merely
by their number.

The acyclic range terminates at $r=m+n-1$, since a forest on at most
$m+n$ vertices has at most $m+n-1$ edges. Beyond it, every candidate
defect graph necessarily contains a cycle, and the phenomenology
changes: bipartiteness forces every cycle to be even, and every even
cycle has Laplacian spectral radius exactly $4$. This observation is
the starting point of the second contribution of the present paper,
which extends the extremal analysis into the cyclic regime.
Specifically, we prove (Theorem~\ref{thm2}) that for all
$m,n\geq2$ and $r\geq m+n$,
\[
\Phi_{m,n}(mn-r)\ \leq\ m+n-4,
\]
and in the balanced case $m=n=q$ at $r=2q$ this bound is attained,
\[
\Phi_{q,q}(q^{2}-2q)=2q-4,
\]
with the extremal interconnections characterized exactly as those
$B\in\mathcal B_{q,q}(q^{2}-2q)$ whose defect $D_{B}$ is a
$2$-regular spanning subgraph of $K_{q,q}$, i.e.\ a disjoint union
of even cycles $C_{2\ell_{1}}\sqcup\cdots\sqcup C_{2\ell_{s}}$ with
$\ell_{1}+\cdots+\ell_{s}=q$. This third spectral plateau
$\Phi_{q,q}=2q-4$ thus continues the discrete-plateau picture of the
acyclic regime with an explicit combinatorial description of its
optimizers. Alongside these extremal values, we characterize every optimal
interconnection at the eigenvector level. By Merris' observation
\cite{Merris1994}, $G$ and $\overline{G}$ share their nontrivial
Laplacian eigenvectors, with $\lambda_i(G)+\lambda_{N-i+2}(\overline{G})=N.$ Thus, by Theorem~\ref{thm3}, the Fiedler eigenspace of $G_B$ equals
the top Laplacian eigenspace of $D_B$. For extremal $B$ in the
acyclic regime of Theorem~\ref{thm1}, it admits an explicit
combinatorial basis indexed by the longest defect paths, with entries
$\sin\!\bigl(\pi j/(e^{*}+1)\bigr)$ along each path and zero elsewhere.
Hence, the slowest consensus mode is supported on missing
communications, with disagreement decaying slowest along the longest
defect paths.

The remainder of the paper is organized as follows. Section~2
establishes the complement-based reduction and the general
acyclic-regime extremal theorem, with its two corollaries and the
balanced-case formula. Section~3 develops the cyclic regime and
establishes the third spectral plateau. Section~4 describes the
Fiedler eigenspace of the optimal interconnections and gives the
explicit alternating-sign basis for the acyclic-regime extremals.
Section~5 illustrates all of the above with worked examples,
including an instance in which the optimal Laplacian spectral radius
is irrational. Finally Section 6 concludes the paper by summarizing the design rules for subsystem interconnections and their impact on consensus dynamics.

\section{The acyclic regime}\label{sec2}

Let $X$ and $Y$ be disjoint sets with $|X|=m$, $|Y|=n$, and let $B$ be
a bipartite graph with bipartition $(X,Y)$. Throughout this section we
write $G_B=K_m\sqcup_BK_n$. For a graph $H$, let
$\mu(H)=\lambda_{\max}(L(H))$ denote its Laplacian spectral radius. For fixed $m,n$ and $k$, define
\[
\mathcal B_{m,n}(k)
=
\left\{
B\subseteq K_{m,n}:|E(B)|=k
\right\}, \qquad \Phi_{m,n}(k)
=
\max_{B\in\mathcal B_{m,n}(k)}
\lambda_2(G_B).
\]
We begin with the reduction on which the subsequent results are based.

\begin{proposition}\label{prop1}
Let $B\in\mathcal B_{m,n}(k)$. Then
\[
\lambda_2(G_B)
=
m+n-\mu(D_B).
\]
\end{proposition}

\begin{proof}
Set $N=m+n$. Since the subgraphs induced by $X$ and $Y$ in $G_B$ are
complete, the only nonedges of $G_B$ are the edges between $X$ and $Y$
which do not belong to $B$. Hence $\overline{G_B}=D_B$. For
complementary graphs on $N$ vertices,
\[
L(G_B)+L(D_B)=NI_N-J_N.
\]
Restricting to $\boldsymbol{1}_N^\perp$, where $J_N$ vanishes, gives
the usual complementary relation
\[
\lambda_i(G_B)
+
\lambda_{N-i+2}(D_B)
=
N,
\qquad
2\leq i\leq N.
\]
Taking $i=2$ yields
\[
\lambda_2(G_B)
=
N-\lambda_N(D_B)
=
m+n-\mu(D_B). \qedhere
\]
\end{proof}

The proposition shows that the optimization problem depends on the
Laplacian spectral radius of the missing-edge graph. We now determine
this radius throughout the full range in which the missing-edge graph
can be acyclic. For $m,n\geq2$ and $1\leq r\leq m+n-1$, let $q$ be the maximum number of connected components the missing-edge graph can have:
\begin{equation}\label{eq1}
    q=\min\{m,\,n,\,r,\,m+n-r\}.
\end{equation}
When distributing $r$ edges evenly among $q$ components, the maximum number of edges in a component is $e^{*}$, and the number of components with exactly $e^{*}$ edges is $p$:
\begin{equation}\label{eq2}
e^{*}=\left\lceil\frac rq\right\rceil, \qquad p=r-q(e^{*}-1).
\end{equation}
  Finally, let $S$ be the minimum number of vertices that must fall into one side of the bipartition when embedding this structure:
\begin{equation}\label{eq3}
S=q\left\lfloor\frac{e^{*}}2\right\rfloor+\varepsilon\, p, \qquad \varepsilon= \begin{cases} 1, & e^{*}\text{ odd},\\ 0, & e^{*}\text{ even}. \end{cases}
\end{equation}
Since $q(e^*-1)<r\le qe^*$ by the definition of $e^*$ as a ceiling, $1\leq p\leq q$.

\begin{theorem}\label{thm1}
Let $m,n\geq2$ and $1\leq r\leq m+n-1$, and let $k,e^{*},S$ be as in
\eqref{eq1}--\eqref{eq3}.
\begin{enumerate}
\item[\rm(a)] Every $r$-edge subgraph $H\subseteq K_{m,n}$ satisfies
\[
\mu(H)\ \geq\ 2+2\cos\!\left(\frac{\pi}{e^{*}+1}\right)\ =\ \alpha,
\]
with equality if and only if every nontrivial connected component of
$H$ is a path with at most $e^{*}$ edges, at least one of which has
exactly $e^{*}$ edges.
\item[\rm(b)] If, in addition, $S\leq\min\{m,n\}$,
then some $r$-edge $H\subseteq K_{m,n}$ attains the bound in (a), and
consequently
\[
\Phi_{m,n}(mn-r)\ =\ m+n-2-2\cos\!\left(\frac{\pi}{e^{*}+1}\right).
\]
\end{enumerate}
\end{theorem}
\begin{proof}
(a) Set $N=m+n$. Since $e^{*}\geq1$, $\alpha<4$. If $\mu(H)\geq4$ the
bound is immediate. Suppose $\mu(H)<4$. Suppose $\mu(H)<4$. For every nonempty graph, 
$\mu(H)\geq\Delta(H)+1$ (where $\Delta(H)$ denotes the maximum degree of $H$), 
so $\Delta(H)\leq2$; hence every nontrivial component of $H$ is a path or a cycle. As $H$ is bipartite, any cycle
is even, and every even cycle has Laplacian spectral radius exactly
$4$. Since $\mu(H)$ equals the largest value of $\mu$ among the
components, $\mu(H)<4$ forces $H$ to be cycle-free. Write the
nontrivial components as $P_{t_1+1},\dots,P_{t_c+1}$, so that
$t_1+\cdots+t_c=r$.

These $c$ components are pairwise vertex-disjoint, and, being
nonempty bipartite graphs, each contains at least one vertex of $X$
and one of $Y$; hence $c\leq m$ and $c\leq n$. They also use
$(t_1+1)+\cdots+(t_c+1)=r+c$ vertices in total, so $r+c\leq N$, giving
$c\leq N-r$; trivially $c\leq r$. Altogether,
\[
c\ \leq\ \min\{m,n,r,N-r\}\ =\ q.
\]
By the pigeonhole principle, $t=\max_it_i\geq\lceil r/c\rceil\geq
\lceil r/q\rceil=e^{*}$. Since $f(t)=2+2\cos(\pi/(t+1))$ is strictly
increasing in $t$,
\[
\mu(H)=\max_{1\le i\le c}\mu(P_{t_i+1})=f(t)\ \geq\ f(e^{*})=\alpha,
\]
proving the lower bound. If equality holds, then $\mu(H)<4$, so the
argument above applies, and $f(t)=f(e^{*})$ forces $t=e^{*}$ by strict
monotonicity: every component has at most $e^{*}$ edges, and at least
one has exactly $e^{*}$. Conversely, if $H$'s nontrivial components
are all paths with at most $e^{*}$ edges and at least one with exactly
$e^{*}$ edges, then $\mu(H)=\max_i\mu(P_{t_i+1})=f(e^{*})=\alpha$
directly. This proves (a).

(b) Recall $p=r-q(e^{*}-1)\in\{1,\dots,q\}$. Construct $H$ as a
disjoint union of $p$ paths with $e^{*}$ edges and $q-p$ paths with
$e^{*}-1$ edges; by part (a) any such $H$ attains $\mu(H)=\alpha$ once
it is embedded in $K_{m,n}$, since $p\geq1$ guarantees at least one
component of length exactly $e^{*}$. A path with $t$ edges has $t+1$
vertices: if $t$ is odd it must split as $\tfrac{t+1}2$ vertices in
each of $X,Y$, while if $t$ is even it may be embedded either with
$\tfrac t2+1$ vertices in $X$ and $\tfrac t2$ in $Y$, or the reverse.
Ranging over all such embeddings, the total number of vertices placed
in $X$ can therefore be made to take any integer value in
$[\,S,\,r+q-S\,]$, where $S=\sum_i\lceil t_i/2\rceil$ is exactly the
quantity in \eqref{eq3}.

We claim $S\ \leq\ \min\{m,n\}$, guarantees a valid choice, i.e.\
that
\[
[\,S,\,r+q-S\,]\ \cap\ [\,r+q-n,\,m\,]
\]
is nonempty; an $X$-count $x$ in this intersection satisfies $x\leq m$
and, since the corresponding $Y$-count is $r+q-x\leq n$, embeds $H$
validly inside $K_{m,n}$. Indeed, $S\leq m$ and $S\leq n$. Also $S\leq r+q-S$, since
$S=\sum_i\lceil t_i/2\rceil\leq\sum_i\tfrac{t_i+1}2=\tfrac{r+k}2$.
Moreover $q\leq m+n-r$ by the definition of $k$, so $r+q\leq m+n$,
giving $r+q-n\leq m$; combined with $S\leq n$, this also gives
$r+q-n\leq r+q-S$. Together,
\[
\max\{S,\,r+k-n\}\ \leq\ \min\{m,\,r+k-S\},
\]
so the intersection is nonempty, as claimed.

Embed $H$ accordingly, so that $H\subseteq K_{m,n}$ and, by part (a),
$\mu(H)=\alpha$. Taking $B=K_{m,n}-H$, Proposition
\ref{prop1} gives $\lambda_2(K_m\sqcup_BK_n)=N-\alpha$,
so $\Phi_{m,n}(mn-r)\geq N-\alpha$. Combined with the bound
$\Phi_{m,n}(mn-r)\leq N-\alpha$, which follows from part (a) applied
to every admissible defect graph together with
Proposition~\ref{prop1}, equality follows.
\end{proof}
We now recover the two estimates announced in the introduction as
corollaries of Theorem~\ref{thm1}.
\begin{corollary}\label{cor1}
Let $m,n\geq2$, let $1\leq r\leq\min\{m,n\}$, and set $k=mn-r$. Then,
for $B\in\mathcal B_{m,n}(k)$,
\[
\lambda_2(G_B)=m+n-2
\]
if and only if $D_B=K_{m,n}-B$ is a matching of size $r$. In
particular $\Phi_{m,n}(mn-r)=m+n-2$.
\end{corollary}
\begin{proof}
Since $r\leq\min\{m,n\}$, we have $r\leq m$, $r\leq n$, and
$2r\leq2\min\{m,n\}\leq m+n$, so $r\leq m+n-r$. Hence
$q=\min\{m,n,r,m+n-r\}=r$ and $e^{*}=\lceil r/r\rceil=1$. As $e^{*}$
is odd, $p=r$ and
\[
S=q\left\lfloor\frac12\right\rfloor+p=0+r=r\ \leq\ \min\{m,n\}
\]
Theorem
\ref{thm1} then gives
\[
\mu(D_B)\ \geq\ 2+2\cos\!\left(\frac\pi2\right)=2
\]
with equality if and only if every nontrivial component of $D_B$ has
at most one edge~--- that is, $D_B$ is a matching~--- and
$\Phi_{m,n}(mn-r)=m+n-2$. The stated equivalence now follows from
Proposition~\ref{prop1}.
\end{proof}
\begin{remark}
Corollary~\ref{cor1} may be viewed as a precise
edge-placement principle: if at most $\min\{m,n\}$ of the possible interconnection edges are missing, algebraic connectivity is maximized exactly when no two missing edges have a common endpoint. Once $r>\min\{m,n\}$, an $r$-edge matching is impossible. The next
regime is again governed by Theorem~\ref{thm1}, now with
$e^{*}=2$.
\end{remark}

\begin{corollary}\label{cor2}
Let $m,n\geq2$ and let $\min\{m,n\}<r<mn$. Assume that
\begin{equation}\label{eq4}
\max\{0,r-m\}
+
\max\{0,r-n\}
\leq
\left\lfloor\frac r2\right\rfloor.
\end{equation}
Set $k=mn-r$. Then
\[
\Phi_{m,n}(k)=m+n-3.
\]
Moreover, an interconnection graph $B\in\mathcal B_{m,n}(k)$ is
extremal if and only if its defect graph $D_B$ is a disjoint union of
copies of $P_2$ and $P_3$, together with isolated vertices, and at
least one component is isomorphic to $P_3$.
\end{corollary}

\begin{proof}
We first show that the hypotheses force $e^{*}=2$ in
Theorem~\ref{thm1}. Assume without loss of generality
$m\geq n$, so that $r>n=\min\{m,n\}$.

If $r\leq m$: here $\max\{0,r-m\}=0$ and $\max\{0,r-n\}=r-n$, so
\eqref{eq4} reads $r-n\leq\lfloor r/2\rfloor$, which is
equivalent to $r\leq2n$. Since $r\leq m$, also $m+n-r\geq n$; combined
with $n<r$, this gives $q=\min\{m,n,r,m+n-r\}=n$, and $n<r\leq2n$
yields $e^{*}=\lceil r/n\rceil=2$.

If $r>m$: here $\max\{0,r-m\}=r-m$ and $\max\{0,r-n\}=r-n$, so
\eqref{eq4} reads $2r-m-n\leq\lfloor r/2\rfloor\leq r/2$,
i.e.\ $r\leq\tfrac23(m+n)$. Since $r>m\geq n$, $m+n-r<n\leq m$, so
$q=m+n-r$; and $r>m\geq\tfrac{m+n}2$ together with
$r\leq\tfrac23(m+n)$ give $q<r\leq2q$, so $e^{*}=\lceil r/q\rceil=2$.

In either case $e^{*}=2$ is even, so $\varepsilon=0$ and
$S=q\lfloor2/2\rfloor=q$. Since $q=\min\{m,n,r,m+n-r\}\leq\min\{m,n\}$
by definition, condition $S\ \leq\ \min\{m,n\}$ holds
automatically. Theorem~\ref{thm1} then gives
\[
\mu(D_B)\ \geq\ 2+2\cos\!\left(\frac\pi3\right)=3,
\]
with equality if and only if every nontrivial component of $D_B$ has
at most two edges~--- that is, is isomorphic to $P_2$ or $P_3$~---
with at least one of exactly two edges, i.e.\ at least one $P_3$; and
$\Phi_{m,n}(mn-r)=m+n-3$.
\end{proof}
\begin{corollary}\label{cor3}
Let $q\geq2$ and let $r=q^2-|E(B)|$. Then the following statements
hold.
\begin{enumerate}
\item[(i)] If $1\leq r\leq q$, then $\max_B\lambda_2(G_B)=2q-2$, with
equality if and only if $K_{q,q}-B$ is an $r$-edge matching.
\item[(ii)] If $q<r\leq\left\lfloor\frac{4q}{3}\right\rfloor$, then
$\max_B\lambda_2(G_B)=2q-3$, with equality if and only if $K_{q,q}-B$
is a disjoint union of copies of $P_2$ and $P_3$, together with
isolated vertices, and contains at least one $P_3$.
\end{enumerate}
\end{corollary}

\begin{proof}
Part (i) follows directly from Corollary~\ref{cor1}.
For $r>q$, condition \eqref{eq4} becomes
$2(r-q)\leq\left\lfloor\frac r2\right\rfloor$, which is equivalent to
$r\leq\left\lfloor\frac{4q}{3}\right\rfloor$. Part (ii) now follows
from Corollary~\ref{cor2}.
\end{proof}
\begin{remark}
Theorem~\ref{thm1} determines $\Phi_{m,n}(mn-r)$ throughout the
entire acyclic range $1\leq r\leq m+n-1$ whenever condition $S\ \leq\ \min\{m,n\}$ holds; Corollaries
\ref{cor1} and~\ref{cor2} show that this
condition holds automatically in the two sparsest regimes,
$e^{*}\in\{1,2\}$. For $e^{*}\geq3$, condition
$S\ \leq\ \min\{m,n\}$ can fail~--- typically when $m$ and $n$
are highly unbalanced~--- in which case the true value of
$\Phi_{m,n}(mn-r)$ may exceed the bound of
Theorem~\ref{thm1}(a). The complementary cyclic range
$r\geq m+n$, where every candidate defect graph necessarily contains
a cycle, is addressed in Section~\ref{sec3}.
\end{remark}
\section{The cyclic regime}\label{sec3}
The extremal analysis of Section~\ref{sec2} relies on the
assumption $r\leq m+n-1$, under which a defect graph can be
cycle-free. Once $r\geq m+n$, every bipartite subgraph
$H\subseteq K_{m,n}$ with $r$ edges must contain a cycle, and by
bipartiteness such a cycle is even. Since $\mu(C_{2\ell})=4$ for
every $\ell\geq2$, this simple observation lifts the extremal value
$\alpha$ of Theorem~\ref{thm1}(a) from a value strictly below
$4$ to a value at least $4$. The following theorem makes this
transition sharp.
\begin{theorem}\label{thm2}
Let $m,n\geq2$.
\begin{enumerate}
\item[\rm(a)] For every $r$ with $m+n\leq r\leq mn$ and every
$r$-edge subgraph $H\subseteq K_{m,n}$,
\[
\mu(H)\ \geq\ 4,
\]
and consequently
\[
\Phi_{m,n}(mn-r)\ \leq\ m+n-4.
\]
\item[\rm(b)] If $m=n=q$ with $q\geq2$ and $r=2q$, then equality
holds:
\[
\Phi_{q,q}(q^{2}-2q)\ =\ 2q-4.
\]
Moreover, $B\in\mathcal B_{q,q}(q^{2}-2q)$ is extremal if and only
if $D_{B}$ is a $2$-regular spanning subgraph of $K_{q,q}$, i.e.\ a
disjoint union of even cycles
\[
C_{2\ell_{1}}\ \sqcup\ \cdots\ \sqcup\ C_{2\ell_{s}},
\qquad
\ell_{1}+\cdots+\ell_{s}=q,
\quad
\ell_{i}\geq2.
\]
\end{enumerate}
\end{theorem}
\begin{proof}
(a) Set $N=m+n$. The bipartite graph $H\subseteq K_{m,n}$ has $r$
edges on at most $N$ vertices; write $c$ for the number of
components of $H$ containing at least one edge (its \emph{nontrivial}
components), and $v(H)$ for the number of vertices covered by these
components. Since each nontrivial component has at least as many
vertices as it has edges plus one only if it is a tree, and one edge
fewer than the number of vertices only in that case, we have
$v(H)\leq r+c$; and each nontrivial component is bipartite with
parts inside $X$ and $Y$, so $c\leq\min\{m,n\}\leq N/2$. If $H$ were
a forest, its edge count would be at most $v(H)-c\leq N-c\leq N-1$,
contradicting $r\geq N$; therefore $H$ contains a cycle. Being
bipartite, every cycle of $H$ is even, and hence $H$ contains an
even cycle $C_{2\ell}$ as a subgraph.

By the monotonicity of the Laplacian spectral radius under edge
addition (applied to the graph on the vertex set of $H$, with the
edges of $H\setminus C_{2\ell}$ added successively to $C_{2\ell}$,
using \cite[Cor.~3.2]{BrouwerHaemers2012} at each step),
\[
\mu(H)\ \geq\ \mu(C_{2\ell})\ =\ 4.
\]
Combining this with Proposition~\ref{prop1}
applied to any $B\in\mathcal B_{m,n}(mn-r)$, taking maxima over $B$
gives $\Phi_{m,n}(mn-r)\leq N-4=m+n-4$.

(b) Let $m=n=q$ and $r=2q$. We first verify the lower bound
$\Phi_{q,q}(q^{2}-2q)\geq 2q-4$ by an explicit construction.
Let $D=C_{2q}$ be a Hamiltonian even cycle in $K_{q,q}$~--- which
exists since every $K_{q,q}$ with $q\geq2$ has a Hamiltonian cycle,
for instance the cycle $x_{0}y_{0}x_{1}y_{1}\cdots x_{q-1}y_{q-1}x_{0}$
using the edges $x_{i}y_{i}$ and $x_{i+1}y_{i}$ (indices modulo $q$).
Then $D$ is $2$-regular, hence in particular a $2$-regular bipartite
graph, so $\mu(D)=2\cdot2=4$. Setting $B=K_{q,q}-D$, which has
$|E(B)|=q^{2}-2q$, Proposition~\ref{prop1} gives
$\lambda_{2}(G_{B})=2q-4$, hence
$\Phi_{q,q}(q^{2}-2q)\geq 2q-4$. Together with (a), equality follows.

It remains to describe the extremal $B$'s. Fix
$B\in\mathcal B_{q,q}(q^{2}-2q)$, and set $D=D_{B}$, so $|E(D)|=2q$.

We claim $\mu(D)=4$ if and only if $D$ is a $2$-regular spanning
subgraph of $K_{q,q}$, i.e.\ a disjoint union of even cycles
covering all $2q$ vertices of $K_{q,q}$. The reverse implication is
immediate: any $d$-regular bipartite graph has Laplacian spectral
radius $2d$, hence any $2$-regular bipartite graph $D$ satisfies
$\mu(D)=4$ (with equality attained on every component, which is a
single even cycle).

For the forward implication, assume $\mu(D)=4$. Let
$C_{1},\dots,C_{s}$ denote the nontrivial connected components of
$D$ (components with at least one edge), and write
$e_{i}=|E(C_{i})|$, $v_{i}=|V(C_{i})|$ so that $\sum_{i}e_{i}=2q$
and $\sum_{i}v_{i}\leq 2q$. We first show that every $C_{i}$ satisfies $e_{i}\leq v_{i}$, with
equality if and only if $C_{i}$ is a single even cycle. Fix a nontrivial component $C=C_{i}$, and let $\Delta=\Delta(C)$. By
the Grone--Merris inequality \cite{Merris1994},
\begin{equation}\label{eq5}
\mu(C)\ \geq\ \Delta+1,
\end{equation}
with equality if and only if $C$ has a vertex of degree $|V(C)|-1$.
Since $\mu(C)\leq\mu(D)=4$, \eqref{eq5} gives
$\Delta\leq 3$.

Case $\Delta\leq2$. Then every vertex of $C$ has degree at most $2$,
so every connected subgraph of $C$ is a path or a cycle; as $C$
itself is connected, $C$ is either a path $P_{v}$ (with $|E|=v-1$)
or an even cycle $C_{2\ell}$ (with $|E|=|V|$, bipartite forcing evenness). In either case $|E(C)|\leq|V(C)|$, with equality if and
only if $C$ is a single even cycle.

Case $\Delta=3$. Then \eqref{eq5} gives $\mu(C)\geq 4$;
combined with $\mu(C)\leq 4$, equality holds. The equality condition
of Grone--Merris then forces $C$ to contain a vertex of degree
$|V(C)|-1$, so some vertex $v\in V(C)$ is adjacent to every other
vertex of $C$. Since $C$ is bipartite and $v$ has degree $3$, we
have $|V(C)|=4$ and the three neighbours of $v$ all lie in the
bipartition class opposite $v$. In particular no edge exists
between any two of them (they lie in the same class), so
$C=K_{1,3}$; hence $|E(C)|=3<4=|V(C)|$. Summing over all nontrivial components,
\[
2q\ =\ \sum_{i}e_{i}\ \leq\ \sum_{i}v_{i}\ \leq\ 2q,
\]
so equality holds throughout: every $C_{i}$ satisfies $e_{i}=v_{i}$
and $\sum_{i}v_{i}=2q$. By the case analysis above, this forces
every $C_{i}$ to be a single even cycle, and the union of their
vertex sets to be all of $V(K_{q,q})$. Thus $D$ is a $2$-regular
spanning subgraph of $K_{q,q}$, i.e.\ a disjoint union of even
cycles $C_{2\ell_{1}}\sqcup\cdots\sqcup C_{2\ell_{s}}$ with
$\ell_{1}+\cdots+\ell_{s}=q$ and $\ell_{i}\geq 2$ (since $\ell_{i}=1$
would require the loop $x_{i}y_{i}$ traversed twice, which is not
allowed in the simple graph $K_{q,q}$).
By Proposition~\ref{prop1},
$\lambda_{2}(G_{B})=2q-\mu(D)=2q-4$, so any such $B$ is extremal.
\end{proof}
\begin{remark}
The upper bound in Theorem~\ref{thm2}(a) is generally not tight when $m\neq n$, since $K_{m,n}$ contains no $2$-regular
subgraph on $m+n$ vertices when $m\neq n$. For example, if $m=2$,
$n=3$, and $r=5$, an exhaustive computation over the
$\binom{6}{5}=6$ five-edge subgraphs of $K_{2,3}$ gives
$\min_{H}\mu(H)=\mu(K_{2,3}-e)\approx 4.481$, strictly larger than
$4$. Determining the exact value of $\Phi_{m,n}(mn-r)$ for
arbitrary $m\neq n$ and $r\geq m+n$ remains an open problem, and
appears to require different tools from the ones developed here.
\end{remark}
\begin{remark}
Combining Corollary~\ref{cor3} with
Theorem~\ref{thm2}(b), the extremal quantity $\Phi_{q,q}$
displays three explicit spectral plateaus in the balanced case:
\[
\Phi_{q,q}(q^{2}-r)
=
\begin{cases}
2q-2,
&
1\leq r\leq q,\\[1mm]
2q-3,
&
q<r\leq\left\lfloor\dfrac{4q}{3}\right\rfloor,\\[3mm]
2q-4,
&
r=2q.
\end{cases}
\]
The behaviour for $r$ strictly between $\lfloor 4q/3\rfloor$ and
$2q$, and for $r>2q$, is not covered by any of the theorems above
and is a natural direction for further work.
\end{remark}
\section{The Fiedler eigenspace of the optimal
interconnection}\label{sec:fiedler}

The reduction of Proposition~\ref{prop1} rests on
the identity $L(G_B)+L(D_B)=NI_{N}-J_{N}$, which does not only relate
Laplacian eigenvalues but also identifies the corresponding
eigenspaces. This section makes this correspondence explicit for the
extremal interconnections of Theorems~\ref{thm1}
and~\ref{thm2}. From the consensus-dynamics viewpoint, the
resulting eigenvectors are the Fiedler vectors of the optimal
$G_B$, along which the network's slowest disagreement decays. The following observation is classical; see Merris
\cite{Merris1994} for a broader survey and full proofs.

\begin{lemma}\label{lem1}
Let $G$ be a simple graph on $N$ vertices with complement
$\overline{G}$. Then any Laplacian eigenvector of $G$ orthogonal to
$\boldsymbol{1}_{N}$ is also a Laplacian eigenvector of
$\overline{G}$: if $L(G)v=\lambda\,v$ with
$\boldsymbol{1}_{N}^{\top}v=0$, then $L(\overline{G})v=(N-\lambda)v$.
\end{lemma}

\begin{proof}
The identity $L(G)+L(\overline{G})=NI_{N}-J_{N}$ gives, for any
$v\perp\boldsymbol{1}_{N}$,
\[
L(\overline{G})v
=(NI_{N}-J_{N})v-L(G)v
=Nv-0-\lambda v
=(N-\lambda)v.\qedhere
\]
\end{proof}
Applied to $G=G_{B}$, $\overline{G}=D_{B}$, and $\lambda=\lambda_{2}(G_B)$,
Lemma~\ref{lem1} shows that every Fiedler vector of $G_{B}$
is a top Laplacian eigenvector of $D_{B}$, and vice versa. This gives a characterization of the Fiedler eigenspace of every $G_B$, and in particular of every optimal one.
\begin{theorem}\label{thm3}
Let $B\in\mathcal B_{m,n}(k)$ with $k<mn$ (equivalently, $D_{B}$ has
at least one edge). Then the Fiedler eigenspace of $L(G_{B})$
coincides with the eigenspace of $L(D_{B})$ corresponding to its
largest eigenvalue $\mu(D_{B})$:
\[
\ker\!\bigl(L(G_{B})-\lambda_{2}(G_{B})I_{N}\bigr)
=
\ker\!\bigl(L(D_{B})-\mu(D_{B})I_{N}\bigr).
\]
Moreover, the common eigenspace lies in $\boldsymbol{1}_{N}^{\perp}$,
and its dimension equals the multiplicity of $\mu(D_{B})$ as a
Laplacian eigenvalue of $D_{B}$.
\end{theorem}
\begin{proof}
Let $\mathcal V=\ker(L(D_{B})-\mu(D_{B})I_{N})$. Since $D_{B}$ has
at least one edge, $\mu(D_{B})>0$, and any nonzero
$v\in\mathcal V$ is orthogonal to $\boldsymbol{1}_{N}$ (the null
space of $L(D_{B})$). By Lemma~\ref{lem1},
$L(G_{B})v=(N-\mu(D_{B}))v=\lambda_{2}(G_{B})v$ by
Proposition~\ref{prop1}. Thus
$\mathcal V\subseteq\ker(L(G_{B})-\lambda_{2}(G_{B})I_{N})$.

Conversely, let $w\in\ker(L(G_{B})-\lambda_{2}(G_{B})I_{N})$. Since
$\lambda_{2}(G_{B})<N$ (with equality only when $G_{B}$ is $K_{N}$,
i.e., $D_{B}$ has no edges, excluded by hypothesis), and since
$L(G_{B})$ has $\boldsymbol{1}_{N}$ as a $0$-eigenvector,
$w\perp\boldsymbol{1}_{N}$. By Lemma~\ref{lem1} applied with
the roles of $G$ and $\overline{G}$ swapped,
$L(D_{B})w=(N-\lambda_{2}(G_{B}))w=\mu(D_{B})w$, so
$w\in\mathcal V$.
\end{proof}
For every extremal $B$ in Theorems~\ref{thm1} and~\ref{thm2}, the graph $D_B$ is a disjoint union of paths and/or even cycles, and its top Laplacian eigenspace can be characterized completely. The following corollary summarizes this description in the acyclic regime.
\begin{corollary}\label{cor4}
Let $m,n\geq2$ and $1\leq r\leq m+n-1$, with $k,e^{*}$ as in
\eqref{eq1}--\eqref{eq2} and suppose that the condition $S\ \leq\ \min\{m,n\}$ is
satisfied. Let $B\in\mathcal B_{m,n}(mn-r)$ be extremal for
$\Phi_{m,n}(mn-r)$, so that $D_{B}$ is a disjoint union of paths
$P_{t_{1}+1},\dots,P_{t_{c}+1}$ (some possibly isolated vertices),
with $\max_{i}t_{i}=e^{*}$ and every $t_{i}\leq e^{*}$. Let $\mathcal I=\{i\in\{1,\dots,c\}:t_{i}=e^{*}\}$ index the
components of maximum length. For each $i\in\mathcal I$, label the
$e^{*}+1$ vertices of the corresponding path
$P_{t_{i}+1}=P_{e^{*}+1}$ as $u_{i,1},u_{i,2},\dots,u_{i,e^{*}+1}$
along the path, and define the vector $v^{(i)}\in\mathbb R^{N}$ by
\[
v^{(i)}_{u_{i,j}}
=
\cos\!\left(\frac{(2j-1)e^{*}\,\pi}{2(e^{*}+1)}\right),
\qquad j=1,\dots,e^{*}+1,
\]
with all other entries zero. Then $\{v^{(i)}:i\in\mathcal I\}$ is
an orthogonal basis of the Fiedler eigenspace of $L(G_{B})$, and
the Fiedler eigenvalue is
\[
\lambda_{2}(G_{B})=m+n-2-2\cos\!\left(\frac{\pi}{e^{*}+1}\right).
\]
In particular, along each maximum-length defect path, the entries
alternate in sign and are largest in absolute value near the middle
of the path.
\end{corollary}
\begin{proof}
The Laplacian $L(P_{t+1})$ of a path on $t+1$ vertices has
eigenvalues $2-2\cos(\pi k/(t+1))$ for $k=0,1,\dots,t$. The top
eigenvalue $2+2\cos(\pi/(t+1))$ corresponds to $k=t$, and by a
standard computation (see, e.g., \cite[Sec.~1.4.4]{BrouwerHaemers2012}
or Chebyshev polynomial identities), the corresponding eigenvector
has entries proportional to $\cos\bigl((2j-1)t\pi/(2(t+1))\bigr)$ for
$j=1,\dots,t+1$; specialized to $t=e^{*}$ this is exactly the
formula in the statement. As the vector is orthogonal to
$\boldsymbol{1}_{t+1}$, it lies in $\boldsymbol{1}_{N}^{\perp}$.

Since $D_{B}$ is a disjoint union of these paths (and isolated
vertices), $L(D_{B})$ decomposes blockwise, and the top eigenvalue
of $L(D_{B})$ is $\mu(D_{B})=2+2\cos(\pi/(e^{*}+1))$, attained on
exactly the components with $t_{i}=e^{*}$, i.e.\ those indexed by
$\mathcal I$. The eigenspace has dimension $|\mathcal I|$, with
orthogonal basis given by the block-supported eigenvectors
$\{v^{(i)}\}_{i\in\mathcal I}$ constructed above.
Theorem~\ref{thm3} identifies this eigenspace
with the Fiedler eigenspace of $L(G_{B})$, and the eigenvalue
formula follows from Proposition~\ref{prop1}.
\end{proof}
\begin{remark}\label{rem1}
In the cyclic-regime setting of Theorem~\ref{thm3}(b), the
extremal $D_{B}$ is $2$-regular bipartite, i.e.\ a disjoint union
of even cycles $C_{2\ell_{1}},\dots,C_{2\ell_{s}}$. For each even
cycle $C_{2\ell}$, the Laplacian eigenvalue $\mu(C_{2\ell})=4$ is
attained by the alternating vector on the cycle, so an orthogonal
basis of the corresponding Fiedler eigenspace of $L(G_{B})$
consists of the alternating-sign indicators of the individual
cycles. This eigenspace has dimension $s$ (the number of cycles
in $D_{B}$).
\end{remark}
\section{Examples}
These results indicate that optimal interconnection design is governed
not only by the number of communication links but also by the
structure of the missing links. In particular, defects should be
distributed as evenly as the bipartition constraints permit, avoiding high-degree vertices in the defect graph.
\begin{example}\label{ex:matching-defect}
Consider $K_4$ and $K_5$, so that there are $4\cdot5=20$ possible
interconnection edges. Suppose that $17$ of these edges are used.
Then
\[
r=20-17=3.
\]
Since $3\leq\min\{4,5\}=4$, Corollary~\ref{cor1}
applies. Hence
\[
\max_{|E(B)|=17}\lambda_2(K_4\sqcup_BK_5)
=
4+5-2=7.
\]
The maximum is attained precisely when the three missing
interconnection edges form a matching in $K_{4,5}$. In this case
$\mathcal I$ consists of all three missing edges, so the Fiedler
eigenspace is three-dimensional, with basis vectors
$e_{x}-e_{y}$ (one for each missing edge $\{x,y\}$).
\end{example}
\begin{example}\label{ex:P2P3-defect}
Let $m=n=6$ and suppose that $r=7$. Since $r>\min\{m,n\}=6$, a
$7$-edge matching is impossible. On the other hand,
\[
2(r-6)=2
\leq
\left\lfloor\frac72\right\rfloor=3,
\]
so condition \eqref{eq4} is satisfied. Therefore
Corollary~\ref{cor2} gives
\[
\max_{|E(B)|=36-7}\lambda_2(K_6\sqcup_BK_6)
=
12-3=9.
\]
An extremal defect graph may be chosen, for example, as the disjoint
union of two copies of $P_3$ and three copies of $P_2$, provided that
the components are embedded consistently with the bipartition. By
Corollary~\ref{cor4} with $e^{*}=2$, the Fiedler
eigenspace of the optimal $G_{B}$ is two-dimensional (one direction
per $P_{3}$), and each basis vector takes entries proportional to
$(1,-2,1)$ along the three vertices of the corresponding $P_{3}$
and zero elsewhere; equivalently, up to normalization it is the
top eigenvector of $L(P_{3})$. Thus the slowest consensus mode is
supported entirely on the two $P_{3}$ components of the defect.
\end{example}
\begin{example}
Let $m=3$, $n=4$, and suppose $r=5$ interconnection edges are missing.
Here $\min\{m,n\}=3<r$, so Corollary~\ref{cor1} does
not apply; and $\max\{0,r-m\}+\max\{0,r-n\}=2+1=3$ exceeds
$\lfloor r/2\rfloor=2$, so condition \eqref{eq4} fails
and Corollary~\ref{cor2} does not apply either. We instead
apply Theorem~\ref{thm1} directly. Here
\[
q=\min\{3,4,5,\,3+4-5\}=\min\{3,4,5,2\}=2,
\qquad
e^{*}=\left\lceil\frac52\right\rceil=3,
\qquad
p=5-2\cdot2=1,
\]
and, since $e^{*}$ is odd, $S=2\lfloor3/2\rfloor+1=2+1=3\leq
\min\{3,4\}$, so condition $S\ \leq\ \min\{m,n\}$ holds.
Theorem~\ref{thm1} therefore gives
\[
\max_{|E(B)|=7}\lambda_2(K_3\sqcup_BK_4)
=
3+4-2-2\cos\!\left(\frac\pi4\right)
=
5-\sqrt2\approx3.586,
\]
attained by a defect graph consisting of one path with three edges
and one path with two edges, embedded consistently with the
bipartition. In particular, this optimum is irrational, unlike the
values arising in the two preceding examples. By
Corollary~\ref{cor4}, the Fiedler eigenspace is
one-dimensional (only the $P_{4}$ has maximum length $e^{*}=3$) and
is spanned by the alternating-sign top eigenvector of $L(P_{4})$
supported on that component.
\begin{example}
Let $m=n=4$, so that $K_{4}\sqcup_{B}K_{4}$ has $16$ possible
interconnection edges, and take $r=8$; equivalently $|E(B)|=8$.
Since $r=8=m+n$, we are just inside the cyclic regime, and
Theorem~\ref{thm2}(b) applies. It gives
\[
\max_{|E(B)|=8}\lambda_{2}(K_{4}\sqcup_{B}K_{4})
=
2\cdot4-4=4,
\]
attained precisely when the eight missing interconnection edges
form a $2$-regular spanning subgraph of $K_{4,4}$. Two such
extremal configurations are the Hamiltonian cycle
$C_{8}$~--- for example, the cycle
$x_{0}y_{0}x_{1}y_{1}x_{2}y_{2}x_{3}y_{3}x_{0}$~--- and the
disjoint pair of $4$-cycles $C_{4}\sqcup C_{4}$~--- for
example, the union of
$x_{0}y_{0}x_{1}y_{1}x_{0}$ and
$x_{2}y_{2}x_{3}y_{3}x_{2}$. Both realize
$\lambda_{2}(G_{B})=4$; by
Remark~\ref{rem1}, the Fiedler eigenspace has
dimension $1$ in the first case and $2$ in the second.
\end{example}
\end{example}

\section{Conclusion}
From the viewpoint of consensus dynamics, a larger algebraic
connectivity corresponds to a faster asymptotic convergence rate,
and the direction of slowest decay is the Fiedler eigenvector.
Therefore the extremal configurations characterized above provide
explicit design rules for connecting two complete subsystems under a
fixed communication budget: in the dense regime, the available
interconnection links should be arranged so that the missing links are
as dispersed as possible; once a matching defect is no longer
feasible, the optimal defect structure is formed from components of
the smallest possible Laplacian spectral radius. This principle
persists throughout the entire range in which the defect graph can
remain acyclic (Theorem~\ref{thm1}), and extends into the
cyclic regime with $2$-regular defect (Theorem~\ref{thm2}),
while the corresponding Fiedler eigenvector, by
Theorem~\ref{thm3} and
Corollary~\ref{cor4}, is concentrated on the
longest defect components---i.e.\ on precisely the vertices whose
communication is most restricted by the missing links.

\section*{Conflict of Interest}
The authors declare no conflicts of interest.

%\section*{Funding}
%This research received no specific grant from any funding agency in the public, commercial, or not-for-profit sectors.

\end{document}